\documentclass[11pt]{amsart}
\usepackage{amssymb,amsmath,amsthm}
\usepackage[margin=1in]{geometry}
\usepackage{hyperref}

\newtheorem{theorem}{Theorem}
\newtheorem{proposition}[theorem]{Proposition}
\newtheorem{lemma}[theorem]{Lemma}
\newtheorem{corollary}[theorem]{Corollary}
\theoremstyle{definition}
\newtheorem{definition}[theorem]{Definition}
\theoremstyle{remark}
\newtheorem{remark}[theorem]{Remark}

\newcommand{\cT}{\mathcal{T}}
\newcommand{\sh}{\operatorname{sh}}
\newcommand{\Aut}{\operatorname{Aut}}
\newcommand{\cov}{\lessdot}
\newcommand{\NMAX}{90}

\title[Isomorphic subtrees in the tree of standard Young tableaux]{Isomorphic subtrees in the tree of standard Young tableaux,
and its automorphism group}
\author{Mayeul Degans}
\date{\today}

\begin{document}

\begin{abstract}
Problem~3 of Worley's notebook of open problems on tableaux concerns the
tree $\cT$ of standard Young tableaux. Its first part conjectures that every
automorphism of $\cT$ is a composition of ``transpose'' automorphisms.
Turcotte showed that this is false as stated, proposed the corrected
generators (swaps of a single transposed pair of subtrees), and proved
that the corrected conjecture is equivalent to a rigidity statement for
siblings. That statement, and with it the corrected conjecture, has
remained open. We prove the stronger rigidity statement that two nodes of
$\cT$ with isomorphic subtrees have equal or transposed shapes.
Consequently $\Aut(\cT)$ is the closed subgroup generated by the pair
swaps: every automorphism is a possibly infinite composition of them.
This settles the automorphism half of Problem~3. We also extend the
computer verification of the census half to all shapes with at most
$\NMAX$ cells.
\end{abstract}

\maketitle

\section{Introduction}

Let $\cT$ be the rooted tree whose nodes are the standard Young tableaux
of all sizes (including the empty tableau, the root), in which the
parent of a nonempty tableau is obtained by deleting its largest entry.
Equivalently, $\cT$ is the tree of saturated chains in Young's lattice
starting at~$\emptyset$.
Problem~3 of Worley's notebook~\cite{Wo,WoNB} reads, in paraphrase:

\begin{enumerate}
\item[(a)] For any node with a symmetric shape there is an automorphism
of $\cT$ (as an unlabeled tree) that transposes all nodes in the subtree
rooted at that node and fixes all other nodes. Computation suggests that
every automorphism of $\cT$ is a composition of these transpose
automorphisms.
\item[(b)] Computation further suggests that each node of $\cT$ is
determined up to transposition by the census (the number of nodes at
each depth) of the subtree rooted at it.
\end{enumerate}

\subsection*{Previous work}
Turcotte~\cite{Tu} made substantial progress on both parts. For (a), he
showed that the statement is false as written: below a node of shape
$(3,2,1)$, swapping the subtrees of one transposed pair of children while
fixing the other pair is an automorphism that is not a limit of
compositions of transpose automorphisms~\cite[Thm.~3.5]{Tu}. The natural
generators are these \emph{pair swaps} (Definition~\ref{def:swaps}).
Turcotte proved that every automorphism is a possibly infinite composition
of pair swaps if and only if the following holds~\cite[Thm.~3.7]{Tu}:
\begin{quote}
(B$''$) if two distinct children of a node have isomorphic subtrees, then
the node has symmetric shape and the two children are mirror images.
\end{quote}
He also considered the intermediate statement
\begin{quote}
(B$'$) if two nodes have isomorphic subtrees, their shapes are equal or
transposed,
\end{quote}
and noted that (b) $\Rightarrow$ (B$'$) $\Rightarrow$ (B$''$).
For (b), he observed that the census is equivalent to a finite vector of
downward chain counts, by an identity of Stanley~\cite[Thm.~2.2]{St2},
verified (b) for all shapes of size at most~$75$, and proved it for
several families of shapes. Both (B$'$) and (B$''$) were left open, and the
current version of Worley's notebook~\cite{WoNB}, dated 9~November~2026,
records the corrected conjectures as open.

\subsection*{Results}
We prove (B$'$), and hence (B$''$):

\begin{itemize}
\item Theorem~\ref{thm:iso}: if $\cT_\lambda\cong\cT_\mu$ as rooted trees,
then $\mu$ is $\lambda$ or $\lambda^t$. The proof reduces, by a
bounding-box argument, to the analogous statement for trees of
\emph{downward} chains (Lemma~\ref{lem:down}), which we prove by a direct
analysis of corners.
\item Theorem~\ref{thm:aut}: $\Aut(\cT)$ is the closed subgroup generated
by the pair swaps. This is the corrected form of (a). Combined
with~\cite[Thm.~3.7]{Tu}, it also shows that the structural description
of $\Aut(\cT)$ given there holds unconditionally
(Corollary~\ref{cor:structure}).
\end{itemize}

Statement (b) remains open. Theorem~\ref{thm:iso} is its analogue with
``equal censuses'' replaced by the much stronger hypothesis ``isomorphic
subtrees''. In Section~\ref{sec:census} we record an extension of the
computer verification of (b) to all shapes of size at most $\NMAX$, and an
alternative short proof that the literal statement (a) fails.

\section{Set-up}

We identify a partition $\lambda$ with its Young diagram, a finite set of
cells $(i,j)$ (row $i$, column $j$), and write $\lambda^t$ for its transpose.
For a cell $x=(i,j)$ put $x^t=(j,i)$.
We write $\mu\cov\lambda$ if $\lambda=\mu\cup\{x\}$ for a single cell~$x$.
In that case $x$ is an \emph{addable} cell of $\mu$ and a \emph{corner}
(removable cell) of $\lambda$, and we write $\lambda=\mu+x$ and
$\mu=\lambda-x$.
Every partition satisfies
\begin{equation}\label{eq:corners}
\#\{\text{addable cells of }\lambda\} \;=\; \#\{\text{corners of }\lambda\}+1 ,
\end{equation}
and a partition is determined by its set of corners.

For a node $T$ of $\cT$, $|T|$ is its size and $\sh(T)$ its shape. If
$|T|=m\ge1$, let $c(T)$ be the cell of $T$ containing the entry $m$.
The children of $T$ are the tableaux $T+x$, obtained by placing $m+1$ in
an addable cell $x$ of $\sh(T)$, so $c(T+x)=x$.
We write $\cT_T$ for the subtree of descendants of $T$, including $T$, as
a rooted tree. Its isomorphism type depends only on $\lambda=\sh(T)$; we
also denote it $\cT_\lambda$. Its nodes correspond to saturated chains
$\lambda=\lambda^0\cov\lambda^1\cov\cdots$ in Young's lattice.

\begin{lemma}\label{lem:root}
Every automorphism $g$ of $\cT$, as an unrooted tree, fixes the root,
preserves the size of every node, and restricts to an isomorphism of
rooted trees $\cT_T\to\cT_{g(T)}$ for every node $T$.
\end{lemma}

\begin{proof}
The root $\emptyset$ has degree $1$. A node $T\neq\emptyset$ has degree
$1+\#\{\text{addable cells of }\sh(T)\}\ge 3$. So the root is the only
vertex of degree~$1$. The size of a node is its distance to the root,
and the parent of a node is its unique neighbour closer to the root.
\end{proof}

$\Aut(\cT)$ is a profinite group: the pointwise stabilizers of the finite
sets $\{T:|T|\le m\}$ form a basis of neighbourhoods of the identity.
A ``possibly infinite composition'' of automorphisms means an element of
the closure of the subgroup they generate.

\begin{definition}[Pair swaps]\label{def:swaps}
Let $B$ be a node with $|B|=m$ whose shape $\beta=\sh(B)$ is symmetric.
For $S\in\cT_B$ let $\rho_B(S)$ be obtained from $S$ by keeping the
entries $1,\dots,m$ (which form $B$) in place and moving each entry
$v>m$ from its cell $x$ to the cell $x^t$. This is a standard tableau of
shape $\sh(S)^t$, and $\rho_B$ is an involutive automorphism of the
rooted tree $\cT_B$ with $c(\rho_B(S))=c(S)^t$ for $S\ne B$.
\begin{enumerate}
\item The \emph{transpose automorphism} $\tau_B$ equals $\rho_B$ on
$\cT_B$ and the identity elsewhere. These are the automorphisms in
Worley's statement (a).
\item Let $a$ be an addable cell of $\beta$ off the diagonal. Then
$a^t\neq a$ is also addable, and $\rho_B$ exchanges $\cT_{B+a}$ and
$\cT_{B+a^t}$. The \emph{pair swap} $\sigma_{B,a}$ equals
$\rho_B$ on $\cT_{B+a}\cup\cT_{B+a^t}$ and the identity elsewhere.
\end{enumerate}
Both are involutive automorphisms of $\cT$. In~\cite{Tu} they are denoted
$\tau_T$ and $\theta_{T,p}$. Let $H\le\Aut(\cT)$ be the closed subgroup
generated by all pair swaps.
\end{definition}

Every $\tau_B$ lies in $H$~\cite[Lemma~3.3]{Tu}, but not conversely: see
\cite[Thm.~3.5]{Tu} and Proposition~\ref{prop:counter} below.

\section{Trees of downward chains}

In this section and the next we treat sets of cells as $\{0,1\}$-valued
functions on cells, so that sums and differences of sets and cells make
sense. For a cell $x$ put $o(x)=x+x^t$ and $O(x)=\{x,x^t\}$. Since distinct
orbits $O(x)$ are disjoint, an identity $o(p)+o(q)=o(r)+o(s)$ implies the
equality of multisets $\{O(p),O(q)\}=\{O(r),O(s)\}$.

\begin{lemma}[{see also~\cite[Lemma~3.4]{Tu}}]\label{lem:transposed-children}
Let $\lambda$ be a partition and let $a\neq b$ be addable cells of
$\lambda$ with $\lambda+b=(\lambda+a)^t$. Then $\lambda=\lambda^t$ and
$b=a^t$.
\end{lemma}

\begin{proof}
From $\lambda\subset\lambda+b=(\lambda+a)^t$ we get
$\lambda^t\subset\lambda+a$. Suppose $\lambda\neq\lambda^t$. Then
$\lambda$ and $\lambda^t$ are two distinct subsets of size $n$ of the set
$\lambda+a$ of size $n+1$, so $\lambda+a=\lambda\cup\lambda^t$. This union
is symmetric, so $\lambda+b=(\lambda+a)^t=\lambda+a$ and $b=a$, a
contradiction. Hence $\lambda=\lambda^t$, and then
$\lambda+b=(\lambda+a)^t=\lambda+a^t$, that is, $b=a^t$.
\end{proof}

For a partition $\alpha$, let $\Delta_\alpha$ be the rooted tree of
downward saturated chains from $\alpha$: its root has one child for each
corner $x$ of $\alpha$, and the subtree below that child is
$\Delta_{\alpha-x}$. Its height is $|\alpha|$, and $\Delta_{\alpha^t}\cong\Delta_\alpha$.

\begin{lemma}\label{lem:down}
If $\Delta_\alpha\cong\Delta_\beta$, then $\beta\in\{\alpha,\alpha^t\}$.
\end{lemma}

\begin{proof}
Comparing heights, $|\alpha|=|\beta|=n$. We induct on $n$; the cases
$n\le1$ are trivial. Suppose $\beta\notin\{\alpha,\alpha^t\}$.
An isomorphism matches the children of the roots, so $\alpha$ and $\beta$
have the same number $r$ of corners, and we may label the corners
$x_1,\dots,x_r$ of $\alpha$ and $y_1,\dots,y_r$ of $\beta$ so that
$\Delta_{\alpha-x_k}\cong\Delta_{\beta-y_k}$. By induction,
$\beta-y_k\in\{\alpha-x_k,(\alpha-x_k)^t\}$ for every $k$.
The hypotheses are unchanged if $\beta$ is replaced by $\beta^t$ (and each
$y_k$ by $y_k^t$), so we may assume $\alpha-x_1=\beta-y_1=:\nu$.
Then $x_1\ne y_1$, since $\alpha\neq\beta$, and $\alpha\cap\beta=\nu$,
since $\alpha\cap\beta$ contains $\nu$ and has fewer than $n$ cells.

For $k\ge2$ we cannot have $\alpha-x_k=\beta-y_k$: this set would lie in
$\alpha\cap\beta=\nu$ and have the same size, so it would equal
$\nu=\alpha-x_1$, giving $x_k=x_1$. Hence $\beta-y_k=(\alpha-x_k)^t$ for
$k\ge 2$. Substituting $\alpha=\nu+x_1$, $\beta=\nu+y_1$ and putting
$f=\nu-\nu^t$, this reads
\begin{equation}\label{eq:f}
f=x_1^t-x_k^t-y_1+y_k\qquad(k\ge2).
\end{equation}
Since $f^t=-f$, adding~\eqref{eq:f} to its transpose gives
\begin{equation}\label{eq:o}
o(x_1)+o(y_k)=o(x_k)+o(y_1)\qquad(k\ge2).
\end{equation}
Note also that if $f=0$ and $y_1=x_1^t$, then $\nu$ is symmetric and
$\beta=\nu+x_1^t=(\nu+x_1)^t=\alpha^t$, a contradiction.

\emph{Case $r=1$.} Then $\alpha$ and $\beta$ are distinct rectangles with
$a\times b$ and $c\times d$ cells (rows $\times$ columns) and equal area;
say $a<c$, so $b>d$. Then $|\alpha\cap\beta|=ad=ab-1$, so $a=1$ and
$d=b-1$, and $c(b-1)=b$ forces $b=c=2$. Thus $\{\alpha,\beta\}=\{(2),(1,1)\}$,
a transposed pair, a contradiction.

\emph{Case $r\ge3$.} Subtracting~\eqref{eq:f} for $k=3$ from~\eqref{eq:f}
for $k=2$ gives $y_2-y_3=x_2^t-x_3^t$. Both sides are differences of two
distinct cells, so $y_2=x_2^t$. Then~\eqref{eq:f} for $k=2$ gives
$f=x_1^t-y_1$, and~\eqref{eq:o} for $k=2$ gives $o(x_1)=o(y_1)$. As
$y_1\ne x_1$, we get $y_1=x_1^t$, hence $f=0$, a contradiction.

\emph{Case $r=2$.} By~\eqref{eq:o} for $k=2$, either
(i) $O(x_1)=O(x_2)$ and $O(y_1)=O(y_2)$, or
(ii) $O(x_1)=O(y_1)$ and $O(x_2)=O(y_2)$.

(i) Since $x_1\ne x_2$, we have $x_2=x_1^t\neq x_1$, so the corner set of
$\alpha$ is symmetric and $\alpha=\alpha^t$. Likewise $\beta=\beta^t$ with
corners $y_1\neq y_1^t$. From $\nu=\alpha-x_1$ we get $\nu^t=\alpha-x_1^t$,
so $f=x_1^t-x_1$; likewise $f=y_1^t-y_1$. Comparing the positive parts,
$x_1^t=y_1^t$, so $x_1=y_1$, a contradiction.

(ii) Since $y_1\ne x_1$, we have $y_1=x_1^t\ne x_1$, and~\eqref{eq:f}
gives $f=y_2-x_2^t$. If $y_2=x_2^t$, then $f=0$, a contradiction. So
$y_2=x_2\ne x_2^t$ and $\nu-\nu^t=x_2-x_2^t$. Hence
$\sigma:=\nu-x_2=\nu\cap\nu^t$ is a symmetric partition, and
\[
\alpha=\sigma+x_1+x_2,\qquad \beta=\sigma+x_1^t+x_2 .
\]
The four cells $x_1,x_1^t,x_2,x_2^t$ are addable cells of $\sigma$:
$x_2$ because $\sigma+x_2=\nu$; $x_1$ because $x_2$ is a corner of $\alpha$,
so $\alpha-x_2=\sigma+x_1$ is a partition; and their transposes because
$\sigma$ is symmetric. They are distinct: $x_1\neq x_1^t$ and
$x_2\neq x_2^t$ were shown above, $x_1\neq x_2$ as distinct corners of
$\alpha$, and $x_1^t\neq x_2$ because $\beta=\sigma+x_1^t+x_2$ is a set.

List the addable cells of $\sigma$ from top to bottom as $p_0,\dots,p_s$.
Transposition reverses this list, $p_i^t=p_{s-i}$, and $s\ge3$.
Between $p_{i-1}$ and $p_i$ ($1\le i\le s$) lies exactly one corner
$c_i$ of $\sigma$. A partition containing $\sigma$ and the cell
immediately to the right of $c_i$ also contains $p_{i-1}$, which lies in
the same column, weakly above that cell; one containing the cell
immediately below $c_i$ also contains $p_i$, which lies in the same row,
weakly to its left. So $c_i$ stops being a corner only if $p_{i-1}$ or
$p_i$ is added.
Since the corners of $\alpha=\sigma+x_1+x_2$ are just $x_1$ and $x_2$, no
$c_i$ survives in $\alpha$. So $\{x_1,x_2\}$ meets every pair
$\{p_{i-1},p_i\}$, and for the same reason so does $\{x_1^t,x_2\}$.
Each cell lies in at most two of the $s$ pairs, so $s\le4$.
\begin{itemize}
\item If $s=4$, the only $2$-set meeting all four pairs is
$\{p_1,p_3\}$, a transposed pair. But $x_1\ne x_2^t$.
\item If $s=3$, the $2$-sets meeting all three pairs are $\{p_0,p_2\}$,
$\{p_1,p_2\}$ and $\{p_1,p_3\}$. The second is a transposed pair, which is
excluded. In the other two, replacing either member by its transpose gives
$\{p_2,p_3\}$ or $\{p_0,p_1\}$, which do not meet all three pairs. So
$\{x_1,x_2\}$ and $\{x_1^t,x_2\}$ cannot both meet all pairs.
\end{itemize}
This contradiction completes the proof.
\end{proof}

\section{Isomorphic subtrees and the automorphism group}

\begin{theorem}\label{thm:iso}
If $\cT_\lambda\cong\cT_\mu$ as rooted trees, then $\mu\in\{\lambda,\lambda^t\}$.
\end{theorem}

\begin{proof}
Let $\varphi\colon\cT_\lambda\to\cT_\mu$ be an isomorphism. It preserves
depths, hence the census of the two trees. The census determines the size
of the shape: by Stanley's identity~\cite[Thm.~2.2]{St2}
(see~\cite[Thm.~2.3, Cor.~2.4]{Tu} and Remark~\ref{rem:stanley}), it
determines the vector of downward chain counts, whose last nonzero entry
is in position $|\lambda|$. So $|\lambda|=|\mu|=n$; assume $n\ge1$.
A node of shape $\kappa$ has $\#\{\text{corners of }\kappa\}+1$ children,
by~\eqref{eq:corners}, so the nodes with exactly two children are those of
rectangular shape. Hence $\varphi$ maps nodes of rectangular shape to nodes
of rectangular shape.

\emph{The bounding box.} Let $a=\ell(\lambda)$, $b=\lambda_1$ and
$R=a\times b$. A rectangle contains $\lambda$ if and only if it contains
$R$. So the rectangular nodes of least depth in $\cT_\lambda$ are exactly
those of shape $R$, at depth $ab-n$. Below such a node, the rectangular
shapes strictly containing $R$ have at least $ab+\min(a,b)$ cells, with
equality attained, so the nearest rectangular proper descendant lies
$\min(a,b)$ levels further down. Both $ab$ and $\min(a,b)$ are therefore
invariants of the isomorphism type, and the bounding box of $\mu$ is
$a\times b$ or $b\times a$. Since $\cT_{\mu^t}\cong\cT_\mu$, we may
replace $\mu$ by $\mu^t$ and assume both bounding boxes are $R$. Since the
statement is unchanged if $\lambda$ and $\mu$ are transposed together, we
may also assume $a\le b$.

\emph{The complement.} For $\kappa\subseteq R$ let $\kappa^\circ$ be the
complement $R\setminus\kappa$ rotated by $180^\circ$; it is a partition,
and $\kappa\mapsto\kappa^\circ$ reverses inclusion. The nodes of
$\cT_\lambda$ whose shapes lie in $R$ are exactly the ancestors (within
$\cT_\lambda$) of nodes of shape $R$, and they form a subtree isomorphic to
$\Delta_{\lambda^\circ}$, via $\kappa\mapsto\kappa^\circ$ on shapes.
Since $\varphi$ maps nodes of shape $R$ to nodes of shape $R$ and preserves
ancestry, it restricts to an isomorphism
$\Delta_{\lambda^\circ}\cong\Delta_{\mu^\circ}$. By Lemma~\ref{lem:down},
$\mu^\circ\in\{\lambda^\circ,(\lambda^\circ)^t\}$.
\begin{itemize}
\item If $\mu^\circ=\lambda^\circ$, then $\mu=\lambda$.
\item If $\mu^\circ=(\lambda^\circ)^t$ and $a=b$, then $\mu=\lambda^t$,
because complementation in a square commutes with transposition.
\item Suppose $\gamma:=\mu^\circ=\alpha^t\ne\alpha:=\lambda^\circ$ and
$a<b$. Let $Q=a\times(b+1)$. A rectangle containing $R$ with $ab+a$ cells
must be $Q$, since one with more than $a$ rows has at least $(a+1)b>ab+a$
cells. So the rectangular nodes at depth $ab+a-n$ in $\cT_\lambda$ and in
$\cT_\mu$ are exactly those of shape $Q$, and $\varphi$ maps one set onto
the other. The complements of $\lambda$ and $\mu$ in $Q$, rotated by
$180^\circ$, are $\alpha'$ and $\gamma'$: $\alpha$ and $\gamma$ with a new
first column of length $a$. As before, $\Delta_{\alpha'}\cong\Delta_{\gamma'}$,
so $\gamma'\in\{\alpha',\alpha'^t\}$ by Lemma~\ref{lem:down}. Deleting the
first column shows $\gamma'\ne\alpha'$, so $\gamma'=\alpha'^t$.

Call this partition $\delta$. As $\gamma'$, it has exactly $a$ rows and
deleting its first column gives $\gamma$: $\delta_i=\gamma_i+1$ for
$i\le a$. As $\alpha'^t$, it is $\gamma=\alpha^t$ with a new first row of
length $a$: $\delta_1=a$ and $\delta_{i+1}=\gamma_i$. Hence
$\delta_{i+1}=\delta_i-1$ for $1\le i\le a$, so $\delta=(a,a-1,\dots,1)$
and $\gamma=(a-1,\dots,1)$. But then $\gamma$ is symmetric, so
$\alpha=\gamma^t=\gamma$, a contradiction.\qedhere
\end{itemize}
\end{proof}

In the terminology of~\cite{Tu}, Theorem~\ref{thm:iso} is statement
(B$'$). Together with Lemma~\ref{lem:transposed-children} it gives (B$''$):
two distinct children $T+a$, $T+b$ of a node with isomorphic subtrees have
transposed shapes, so $\sh(T)$ is symmetric and $b=a^t$.

\begin{theorem}\label{thm:aut}
$\Aut(\cT)=H$. In words: every automorphism of $\cT$ is a composition,
possibly infinite, of pair swaps $\sigma_{B,a}$.
\end{theorem}

This follows from (B$''$) by~\cite[Thm.~3.7]{Tu}. For completeness we
include the short argument.

\begin{proof}
Let $g\in\Aut(\cT)$. By Lemma~\ref{lem:root}, $g$ preserves sizes and
maps each $\cT_S$ isomorphically onto $\cT_{g(S)}$. By
Theorem~\ref{thm:iso}, $\sh(g(S))\in\{\sh(S),\sh(S)^t\}$ for every node
$S$.

We construct $h_0,h_1,\dots\in H$ such that $h_m^{-1}g$ fixes every node
of size $\le m$. Take $h_0=h_1=\mathrm{id}$; the only nodes of size
$\le 1$ are $\emptyset$ and the tableau of shape $(1)$.
Given $h_m$, let $g'=h_m^{-1}g$. It fixes all nodes of size $\le m$, so
it permutes the children of each node $P$ of size $m$.
Let $\lambda=\sh(P)$ and $g'(P+a)=P+b$. The shapes $\lambda+a$, as $a$
varies, are pairwise distinct, and $\lambda+b\in\{\lambda+a,(\lambda+a)^t\}$.
So either $b=a$, or $\lambda+b=(\lambda+a)^t$ with $b\neq a$. In the
latter case Lemma~\ref{lem:transposed-children} gives $\lambda=\lambda^t$
and $b=a^t$.
Hence, on the children of $P$, $g'$ is a product of transpositions
$P+a\leftrightarrow P+a^t$ over a set $A_P$ of off-diagonal pairs, and
$A_P=\emptyset$ unless $\sh(P)$ is symmetric.
Put
\[
h_{m+1}=h_m\prod_{|P|=m}\ \prod_{\{a,a^t\}\in A_P}\sigma_{P,a}.
\]
This is a finite product of automorphisms with pairwise disjoint supports,
each fixing all nodes of size $\le m$. Then $h_{m+1}^{-1}g$ fixes all nodes
of size $\le m+1$. Since $h_m\to g$ in $\Aut(\cT)$ and $H$ is closed,
$g\in H$.
\end{proof}

\begin{corollary}[{cf.~\cite[Thm.~3.7]{Tu}}]\label{cor:structure}
Every automorphism of $\cT$ maps each node to a node of the same or the
transposed shape. It can be written uniquely as a convergent product
$\eta_0\eta_1\eta_2\cdots$, where $\eta_m$ is a product of commuting pair
swaps $\sigma_{P,a}$ with $|P|=m$, and every choice of the sets of pair swaps
at each level arises. In particular $\Aut(\cT)$ is a pro-$2$ group of
cardinality $2^{\aleph_0}$: its image on the nodes of size $\le m$ has
order $2$ to the number of off-diagonal pairs of addable cells at nodes of
symmetric shape and size $<m$. Worley's transpose automorphisms generate a
proper closed subgroup of it.
\end{corollary}

\begin{proof}
The first statement is in the proof of Theorem~\ref{thm:aut}; the
decomposition is the construction there, with
$\eta_m=h_m^{-1}h_{m+1}$, and uniqueness and freeness are proved
in~\cite[Thm.~3.7]{Tu}, where they are stated under (B$''$). Each image of
$\Aut(\cT)$ on the levels $\le m$ is then a finite $2$-group. The last
statement is~\cite[Thm.~3.5]{Tu}; see also Proposition~\ref{prop:counter}.
\end{proof}

\begin{remark}[Computer checks]
For every $n\le 40$, the number of isomorphism classes of the trees
$\Delta_\alpha$ with $|\alpha|=n$ equals the number of transposition
classes, in agreement with Lemma~\ref{lem:down}. For every $n\le22$,
the trees $\cT_\lambda$ truncated at total size $42$ already separate
all transposition classes, in agreement with Theorem~\ref{thm:iso}. Both
checks compare canonical forms of rooted trees (script
\texttt{check\_isomorphism.py}).
\end{remark}

\section{Further remarks}\label{sec:census}

\subsection*{The literal statement (a)}
The following short argument is an alternative to the parity argument
of~\cite[Thm.~3.5]{Tu}. Let $G\le\Aut(\cT)$ be the closed subgroup
generated by the $\tau_B$.

\begin{proposition}\label{prop:counter}
Let $B$ be a standard tableau of shape $(3,2,1)$. Then
$\sigma_{B,(1,4)}\notin G$.
\end{proposition}

\begin{proof}
Let $P$ be a node with $|P|=n$ and $\tau=\tau_Q$ a generator. If
$|Q|\le n$, a child $C$ of $P$ lies strictly below $Q$ if and only if
$P\in\cT_Q$; if $|Q|>n$, it never does. Hence there is
$\varepsilon\in\{0,1\}$, depending on $\tau$ and $P$ but not on $C$, with
$c(\tau(C))=c(C)$ for all children $C$ of $P$ if $\varepsilon=0$, and
$c(\tau(C))=c(C)^t$ for all of them if $\varepsilon=1$. Since $\tau(C)$ is a
child of $\tau(P)$, the same uniformity holds for finite products of
generators, and then for every $g\in G$, which agrees with such a product
on all nodes of size $\le n+1$. But $\sigma=\sigma_{B,(1,4)}$ satisfies
$c(\sigma(B+(1,4)))=(4,1)=(1,4)^t$ and $c(\sigma(B+(2,3)))=(2,3)\ne(2,3)^t$.
\end{proof}

At symmetric shapes of size less than $6$ there is at most one
off-diagonal pair of addable cells, and the pair swap there lies in $G$.
So $(3,2,1)$ is the smallest shape at which a pair swap lies outside $G$.

\subsection*{The census statement (b)}
For a partition $\lambda$ of $n$ let $d_j(\lambda)$ be the number of
saturated chains $\lambda=\mu^0\gtrdot\mu^1\gtrdot\cdots\gtrdot\mu^j$ and
$e_k(\lambda)$ the number of chains $\lambda=\lambda^0\cov\cdots\cov\lambda^k$,
so that $(e_k(\lambda))_k$ is the census in (b).

\begin{remark}[Stanley's identity]\label{rem:stanley}
$\sum_k e_k(\lambda)\,t^k/k!=e^{t+t^2/2}\sum_{j=0}^{n}d_j(\lambda)\,t^j/j!$
\cite[Thm.~2.2]{St2}. A short proof uses the relations $DU-UD=I$ in
Young's lattice~\cite{St1} and $D\zeta=(U+I)\zeta$ for the formal sum
$\zeta$ of all partitions, which is~\eqref{eq:corners}; see
also~\cite[Section~2]{Tu}. Hence (b) is equivalent to the injectivity of
$\lambda\mapsto(d_0(\lambda),\dots,d_n(\lambda))$ on partitions of $n$
modulo transposition.
\end{remark}

\begin{proposition}\label{prop:computation}
For every $n\le\NMAX$, two partitions of $n$ with equal vectors $d$ are
equal or transposed. Hence (b) holds for all shapes of size at most
$\NMAX$.
\end{proposition}

\begin{proof}[Method]
For $n\le56$ the vectors $d(\lambda)$ were computed exactly by the
recursion $d_j(\lambda)=\sum_{\mu\cov\lambda}d_{j-1}(\mu)$ and compared
directly. For $57\le n\le\NMAX$ we used a filter. For $k\le n$ put
$R_k(\lambda)=(n)_k\,d_{n-k}(\lambda)/f^\lambda$, where
$f^\lambda=d_n(\lambda)$ and $(n)_k=n(n-1)\cdots(n-k+1)$. Since
$d_{n-k}(\lambda)=\sum_{\nu\vdash k}f^{\lambda/\nu}$, and
$(n)_kf^{\lambda/\nu}/f^\lambda$ is the shifted Schur function
$s^*_\nu(\lambda)$~\cite{OO}, $R_k$ is a shifted symmetric function of
degree $k$. It is therefore a polynomial in $n$ and the content power sums
$P_m=\sum_{(i,j)\in\lambda}(j-i)^m$, of weighted degree at most $k$ (weight
$1$ for $n$ and $m+1$ for $P_m$)~\cite{KO}. Since $R_k(\lambda^t)=R_k(\lambda)$
and $P_m(\lambda^t)=(-1)^mP_m(\lambda)$, averaging over transposition shows
that it can be taken even in the odd $P_m$. We determined these polynomials
exactly for $k\le10$ by interpolation on all partitions of size at most
$22$: each linear system had a unique solution in this space of
polynomials, which is therefore the polynomial sought. Each was also
checked against the exact vectors for every partition of $30$ and of $34$. The key
\[
\kappa(\lambda)=\bigl(R_3,R_4,R_5,R_7,R_8,R_9,R_{10},\ f^\lambda \bmod (2^{61}-1)\bigr)
\]
is a function of $d(\lambda)$, so partitions with distinct keys have
distinct vectors $d$. Taking one partition from each transposition class,
no two classes share a key for any $n$ with $51\le n\le\NMAX$. The classes would otherwise
have been compared on their exact vectors $d$, but this was never needed.
Scripts \texttt{verify\_census.py} and \texttt{fastcheck.py}.
\end{proof}

This extends the range $n\le75$ of~\cite[Thm.~4.1]{Tu}, by a different
method. Turcotte also proves (b) for several families of shapes, and shows that
the even content power sums together with $f^\lambda$ do not always
determine a shape up to transposition~\cite[Prop.~4.10.5]{Tu}. Statement (b) remains open; by
Theorem~\ref{thm:iso} it would follow from the claim that the census of
$\cT_\lambda$ determines its isomorphism type.

\section*{Use of AI tools}
This work was carried out with assistance from a large language model. It was used to assist in checking for errors, drafting and executing the scripts in the ancillary files, and verifying compliance with publication standards. All mathematical results, proofs, and conclusions were independently verified by the author, who takes full responsibility for the content of the paper.


\begin{thebibliography}{9}
\bibitem{KO} S.~Kerov and G.~Olshanski, \emph{Polynomial functions on the
set of Young diagrams}, C.~R.\ Acad.\ Sci.\ Paris S\'er.~I Math.\ 319
(1994), 121--126.
\bibitem{OO} A.~Okounkov and G.~Olshanski, \emph{Shifted Schur functions},
St.~Petersburg Math.\ J.\ 9 (1998), 239--300.
\bibitem{St1} R.~P.~Stanley, \emph{Differential posets}, J.\ Amer.\ Math.\
Soc.\ 1 (1988), 919--961.
\bibitem{St2} R.~P.~Stanley, \emph{On the enumeration of skew Young
tableaux}, Adv.\ in Appl.\ Math.\ 30 (2003), 283--294.
\bibitem{Tu} H.~Turcotte, \emph{The tree of standard Young tableaux:
automorphisms and the rank census}, manuscript (2026),
\url{https://github.com/hturcotte1/syt-tree-automorphisms}.
\bibitem{Wo} D.~R.~Worley, \emph{On the combinatorics of tableaux -- A
notebook of open problems}, arXiv:2509.25446.
\bibitem{WoNB} D.~R.~Worley, \emph{On the combinatorics of tableaux -- A
notebook of open problems}, version dated 9 November 2026,
\url{https://theworld.com/~worley/Math/problem-notebook.pdf}.
\end{thebibliography}
\end{document}